\documentclass[11pt,a4paper]{article}
\usepackage[left=25mm,right=25mm,top=26mm,bottom=26mm,headheight=14pt]{geometry}
\usepackage{amsmath,amssymb,amsthm,booktabs,graphicx,xcolor,caption,microtype,fancyhdr}
\usepackage{hyperref}
\definecolor{ink}{HTML}{183D61}
\definecolor{teal}{HTML}{006D63}
\hypersetup{colorlinks=true,linkcolor=ink,citecolor=teal,urlcolor=teal,
 pdftitle={Certified sequential minimax design for dynamical systems: robust peak paths and reduced-order decisions},
 pdfauthor={Saman Khorramian},
 pdfsubject={Certified sequential minimax design, robust peak response, and reduced-order decisions},
 pdfkeywords={sequential minimax; robust design; peak response; model reduction; interval arithmetic}}
\newtheorem{theorem}{Theorem}[section]
\newtheorem{proposition}[theorem]{Proposition}
\newtheorem{lemma}[theorem]{Lemma}
\newtheorem{corollary}[theorem]{Corollary}
\newcommand{\R}{\mathbb R}

\newcommand{\ii}{\mathrm i}
\newcommand{\dd}{\mathrm d}
\newcommand{\norm}[1]{\lVert #1\rVert}

\newcommand{\Pset}{\mathcal P}
\newcommand{\Zset}{\mathcal Z}
\newcommand{\Wset}{\mathcal W}
\newcommand{\act}{\mathcal A}
\newcommand{\co}{\operatorname{conv}}

\newcommand{\doi}[1]{\href{https://doi.org/#1}{doi:\nolinkurl{#1}}}
\numberwithin{equation}{section}
\title{\vspace{-1.3cm}\color{ink}\Large\bfseries Certified sequential minimax design for dynamical systems:\\[3pt] robust peak paths and reduced-order decisions}
\author{Saman Khorramian\\[2pt]
\small Czech Technical University in Prague\\
\small Artificial Intelligence Center}
\date{}
\begin{document}
\maketitle
\begin{abstract}
Which truss design requires the lowest power rating when the load amplitude is uncertain? At a 5\% uncertainty radius, an intermediate design is better than both the nominal design and the design optimal at a 10\% radius. Transferring one area increment to the fourth bay yields a certified rating at least $2.38\,\mathrm{W}$ below either alternative. A second example illustrates how accurately computing the peak of a reduced model can nevertheless lead to an incorrect design decision. For two resistive--capacitive (RC) ladders sharing a conductance budget, a two-node-per-ladder approximation selects a 49\% share for the first ladder, whereas the full model with 64 nodes per ladder selects 51\%. Evaluated in the full model, the 49\% allocation has a peak voltage more than $26.8\,\mathrm{mV}$ above that of the 51\% allocation. We certify both decisions using full-period peak enclosures and slope bounds for all potentially active response branches, without assuming a unique maximizing phase. Among the 3,615 truss allocations, the optimum switches at uncertainty radii near 1.236\% and 9.583\%. The intermediate design also uniquely minimizes worst-case regret when the uncertainty radius is unknown at the time of design. For the ladders, a boundary-residual estimate certifies the one-percentage-point grid choice using 16 nodes per ladder. For every finite ladder length $n\ge32$, the continuous allocation problem has a unique minimizer. These certificates apply to the stated mathematical models and do not constitute physical measurements.
\end{abstract}

\section{Introduction}\label{sec:intro}
A reversible drive can return as much energy as it draws over a cycle and still exceed its power rating. An actuator moving a robotic arm, for example, supplies power during acceleration and may have to absorb it during braking. Net work alone cannot size the drive for either event. We therefore study the largest magnitude of instantaneous power, leaving losses and thermal limits as separate design questions.

How much material should a designer move toward an uncertain load? Consider the four-bay truss in Figure~\ref{fig:truss}. Starting from the nominal optimum $A$, a designer can move $40\,\mathrm{mm}^2$ of area per leg from the first bay to the fourth to obtain the optimum $B$ at a 10\% uncertainty radius. If the vertical pulse amplitude can vary by only five percent, \emph{neither} choice is best. Moving just $20\,\mathrm{mm}^2$ gives design $D$, which reduces the required rating by at least $2.38\,\mathrm{W}$ relative to $A$ and $2.75\,\mathrm{W}$ relative to $B$ (Table~\ref{tab:truss}).

A second decision concerns two resistive--capacitive (RC) ladders sharing a conductance budget on a 1-percentage-point grid (Figure~\ref{fig:circuit}). We seek the lowest voltage rating that covers both inputs. In the two-node-per-ladder approximation, assigning $49\%$ to the first ladder uniquely minimizes the larger peak voltage. In the full 64-node-per-ladder model, the best allocation is $51\%$. Using the two-node choice costs over $26.8\,\mathrm{mV}$ in the full model (Figure~\ref{fig:ladder}). The reduced calculation separates its winner from every rival. Refining the phase search cannot repair the error due to the omitted states.

\subsection{What counts as evidence?}
Both examples ask the same question: \emph{when is the evidence strong enough to choose one design over another?} We distinguish three levels of verification for a specified model.
\begin{enumerate}
\setlength{\itemsep}{2pt}
\item \textbf{Peak enclosure.} Bound a design's peak from below and above. One instant can give a lower bound. The upper bound must cover every instant and admissible load, including the effect of any omitted states.
\item \textbf{Pairwise comparison.} A feasible design beats a rival if its upper bound falls below the rival's lower bound. Overlapping intervals leave the order unresolved.
\item \textbf{Global decision.} Account for every admissible alternative. To claim a unique winner, establish feasibility and exclude every rival. To claim a switch, establish the tie and the ordering on both sides.
\end{enumerate}
A calculation can reach the third level for a reduced model while leaving the full-model decision unresolved.

\begin{center}
\small\setlength{\tabcolsep}{5pt}
\begin{tabular*}{\linewidth}{@{\extracolsep{\fill}}p{.205\linewidth}p{.325\linewidth}p{.41\linewidth}@{}}
\toprule
\textbf{Decision} & \textbf{Pairwise evidence} & \textbf{What establishes the winner}\\
\midrule
Truss, $5\%$ radius & $D$ beats $A$ and $B$ by at least $2.38\,\mathrm{W}$ each. & One phase excludes 3,612 other designs; slope bounds locate the worst load (Section~\ref{sec:truss}).\\[4pt]
Ladders, $n=64$ & $51\%$ beats the two-node choice of $49\%$ by over $26.8\,\mathrm{mV}$. & With 16 nodes per ladder, bounds on the omitted response exclude all 100 rivals (Section~\ref{sec:compare}).\\
\bottomrule
\end{tabular*}
\end{center}
Physical validation is a separate question. Section~\ref{sec:scope} derives the error tolerances that would preserve a decision; it does not measure those errors.

\subsection{What carries over from the companion work?}
The companion work~\cite{companion} gives scalar full-period curvature bounds, transfer estimates and strict comparison tests. We reuse its four-bay geometry, material budget, nominal pulse, candidate $A$ and witness phase. Its numerical nominal screen admitted 2,604 allocations; it did not certify feasibility by outward rounding. We use neither that list nor the separate zero-power certificate for rotating loads.

Here Theorem~\ref{thm:time} combines vector outputs, cellwise curvature, uncertain node values and local surrogate error. We compare all 3,615 allocations over a continuum of uncertainty radii, then treat worst regret and a prescribed load mean. Projection, residual estimates and adjoint identities are standard tools. For the ladders we derive an output bound independent of the omitted length and use slope bounds to prove uniqueness of the continuous allocation and rank neighboring grid points.

\subsection{Relation to existing approaches}
Peak input power differs from mean work and dynamic compliance. Semidefinite formulations address peak power under harmonic forcing~\cite{heidari,ma}. In particular, Ma et al.~\cite{ma} minimize peak power in truss topology design using trigonometric nonnegativity and convex relaxations. We keep the topology and material budget fixed and ask which catalogue allocation minimizes the worst peak as one load amplitude varies. Although the force--velocity product is quadratic in that amplitude, the peak magnitude need not be quadratic or attain its maximum at an endpoint. We prove the endpoint property where we use it. Related work on minimum-weight subresonant frames treats peak power as a robust constraint~\cite{tyburec}.

The epigraph of a peak has one inequality per admissible scenario, time, and output choice, as in semi-infinite programming. Discretization error and inexact separation oracles are established topics~\cite{still,oustry}. Our finite-catalogue arguments do not require convexity in the design. They combine a lower bound at a particular admissible scenario, time, and output choice with upper bounds valid over the whole admissible response set. The derivative arguments specialize the maximum rule of Danskin~\cite{danskin} and the nonsmooth calculus of Clarke~\cite{clarke}. We use these tools for strict comparisons, not to infer global optimality from stationarity.

Projection for parametric systems~\cite{benner}, reduced-basis output bounds~\cite{prud} and peak-oriented reduction~\cite{santarelli} address different aspects of approximation. Qian et al.~\cite{qian} bound errors in a cost functional and its gradient for reduced-basis trust-region optimization. Our test asks whether portwise error bounds separate the full-model winner from every competing allocation. We do not infer a ranking from the accuracy of a reduced minimum alone.

\paragraph{Practical implications.}
One phase can rule out a design if its response already exceeds a rival's certified rating. To size the drive, however, we must cover the whole cycle. Likewise, checking just the largest load is enough only once we know that no smaller load gives a larger peak. For the truss comparison, see Table~\ref{tab:truss} and Figure~\ref{fig:path}; for the ladder comparison, see Figure~\ref{fig:ladder}. Sections~\ref{sec:active} and~\ref{sec:bounds} explain how to identify possible peak responses and bound what sampling or model reduction might miss.

\section{The design and the worst response}\label{sec:game}
\subsection{Response map and information structure}
The designer commits first. We then ask which permitted load, time and output component give the largest response. The notation below separates the design from what can vary after commitment.
\begin{center}
\small
\begin{tabular*}{\linewidth}{@{\extracolsep{\fill}}lll@{}}
\toprule
\textbf{Symbol and role} & \textbf{Four-bay truss} & \textbf{Two RC ladders}\\
\midrule
$p\in\Pset$, design & Leg areas $a$ ($\mathrm{mm}^2$) & First ladder's budget share $p$\\
$w\in\Wset$, scenario & Multiplier $b\in[1-\delta,1+\delta]$ & Fixed input currents (A)\\
$t$, time or phase & Phase $\theta$ (rad) & Phase $\theta$ (rad)\\
$g$, output & Input power $P_a$ (W) & Voltages $(y_1,y_2)$ (V)\\
$d$, output selector & Sign of power & Port and sign\\
$C(p)$, worst peak & Robust rating $R_a(\delta)$ (W) & Larger port peak (V)\\
\bottomrule
\end{tabular*}
\end{center}
Let $p$ belong to a nonempty compact design set $\Pset\subset\R^m$, $w$ to a nonempty compact metric scenario space $\Wset$, and $t$ to a compact interval $T$ or a phase circle. Use a common phase coordinate if the physical period depends on $p$. A response may arise from
\begin{equation}\label{eq:ode}
 \dot x=F(t,x,p,w),\qquad y=G(t,x,p,w),\qquad g=\mathcal H(t,y,p,w).
\end{equation}
Here $F$ governs the state, $G$ extracts the quantities of interest and $\mathcal H$ combines them into the output whose peak we bound. We require a specified trajectory and a jointly continuous output $g$. On a finite horizon, continuous initial data, continuous $F$ uniformly Lipschitz in $x$ on a common domain of existence, and continuous output maps suffice by continuous dependence. A periodic solution instead requires a selection rule. The first model is an undamped structure: we select the particular solution containing only the prescribed frequencies and exclude arbitrary free vibrations. None of the following existence claims selects a branch at a bifurcation.

For a finite-dimensional real output use a norm $\norm{\cdot}$, with dual unit ball $D_*$. The robust peak and its design value are
\begin{equation}\label{eq:game}
 C(p)=\max_{w,t}\norm{g(t,p,w)}=\max_{z\in\Zset}H(p,z),\qquad
 V=\min_{p\in\Pset} C(p),
\end{equation}
where $z=(w,t,d)\in\Zset=\Wset\times T\times D_*$ and $H=d^\top g$. For scalar magnitudes the two signs suffice; the infinity norm of several ports needs only signed coordinate vectors. Robust response constraints can be imposed by closed sublevel sets of other such peaks. In what follows $\Pset$ includes the constraints unless a larger search set is specified.

Joint continuity on a compact product gives attainment and
\begin{equation}\label{eq:nonexp}
 |C(p)-C(q)|\le\max_{w,t}\norm{g(t,p,w)-g(t,q,w)}.
\end{equation}
Indeed, evaluate the difference at a maximizer for the larger peak and use the reverse triangle inequality. Uniform continuity then gives continuity of $C$ and existence of an optimal design. The same proof compares two models at one design. A uniform error $e$ on a common feasible set bounds the true loss of an exact surrogate minimizer by $2e$: use the inequality at both minimizers. It says nothing about feasibility under a different constraint model.

\subsection{Commitment does not imply a saddle}
In~\eqref{eq:game} the design is fixed first. Phase selects the worst instant in a waveform; it is not a strategic agent. Phase and scenario maxima commute on a product domain, but in general
\begin{equation}\label{eq:order}
 \max_z\min_p H(p,z)\ \le\ \min_p\max_z H(p,z).
\end{equation}
If $(p_*,z_*)$ is a global sequential solution, it satisfies $H(p_*,z)\le H(p_*,z_*)\le C(p)$ for all $p,z$. A pure saddle would also require $H(p_*,z_*)\le H(p,z_*)$ for every $p$. There is no convexity--concavity assumption here that would justify a minimax interchange~\cite{sion}. For example, announcing the ladder port \emph{before} conductance is allocated, while still maximizing over phase afterward, lowers the value by at least $0.437496823\,\mathrm{V}$ for each finite $n\ge32$ (Section~\ref{sec:continuous}). Announcing phase and sign as well can only lower the reversed value further or leave it unchanged.

Restricting the admissible response set to a local neighborhood changes the question as well~\cite{jin}. Take $p\in[-1,1]$ and two outputs $1+p,1-p$. The full peak $1+|p|$ is minimized at zero. In the discrete topology on the two ports, a sufficiently small neighborhood of either active port contains that port alone. Its affine payoff can be decreased by moving $p$ in one direction. Thus neither active pair gives local minimality against responses confined to a shrinking neighborhood of that port. A local phase search cannot replace maximization over all competing responses.

\subsection{Active slopes rather than peak tracking}\label{sec:active}
A response is \emph{active} if it attains the peak. For example, at a split where the two ladder voltages have equal peak magnitudes, each port contributes an active response, possibly at a different phase. As the split changes, the larger peak can switch ports. Differentiating just one of them would miss this change.

Suppose $H$ extends to an open design neighborhood with continuous design gradient, jointly in $(p,z)$. Write $\act(p)=\{z:H(p,z)=C(p)\}$. The one-sided directional derivative is
\begin{equation}\label{eq:danskin}
 C'(p;v)=\max_{z\in\act(p)}\nabla_p H(p,z)^\top v.
\end{equation}
For a lower bound, keep any maximizer at $p$ fixed. For the upper bound, take maximizers at $p+hv$ along a sequence realizing the upper limit as $h\downarrow0$. Compactness supplies a converging subsequence; its limit is active by continuity. Uniform first-order expansion gives the upper bound. The argument also allows directions converging to $v$. This is the compact smooth-branch form of Danskin's rule~\cite{danskin}.

For a convex feasible set, a local minimum must satisfy
\[
 0\in\co\{\nabla_pH(p,z):z\in\act(p)\}+N_{\Pset}(p),\qquad
 N_{\Pset}(p)=\{u:u^\top(q-p)\le0\ \forall q\in\Pset\}.
\]
Otherwise separation of the compact gradient hull from $-N_{\Pset}(p)$ gives a tangent direction strictly decreasing every active branch, contradicting~\eqref{eq:danskin} along feasible directions approaching it. Equivalently, the gradient hull is the Clarke subdifferential here~\cite{clarke}: allowing the base point to vary in the upper-bound argument gives the same support function. The condition is not a global test, nor is it useful for isolated catalogue entries.

\begin{lemma}[Slope enclosure for an envelope]\label{lem:slope}
Let $C(s)=\max_z H(s,z)$ on a compact interval with the regularity above. Suppose every active scalar derivative $\partial_s H(s,z)$ lies in $[l,u]$. For $s_1<s_2$,
\[
 l(s_2-s_1)\le C(s_2)-C(s_1)\le u(s_2-s_1).
\]
Bounds on consecutive subintervals may be added. For two envelopes, subtract the upper slope of the second from the lower slope of the first to bound the slope of their difference from below.
\end{lemma}
\begin{proof}
The branch derivatives are uniformly bounded on the compact product, so the maximum is Lipschitz, hence absolutely continuous. At almost every $s$, its derivative exists and belongs to the stated interval by~\eqref{eq:danskin}. Integrate and subtract the resulting inequalities. No differentiable path of maximizing phases is needed.
\end{proof}

A \emph{witness} is one admissible response choice $z$. Its value bounds the peak from below, whether or not it maximizes. A single witness may rule out a competitor, but its slope need not be the slope of the peak. The truss path in Proposition~\ref{prop:path} requires slope bounds on every potentially active phase. Lemma~\ref{lem:active} gives such bounds for the ladders without locating those phases.

\begin{proposition}[An ordered robust design path]\label{prop:path}
Let $C_i(b)$ be fixed-load peaks for $q$ designs feasible throughout $[1-d,1+d]$. On each member of a finite partition of this entire load interval, suppose the hypotheses of Lemma~\ref{lem:slope} hold with bounds satisfying
\begin{equation}\label{eq:chain}
 l_q>0,\qquad l_i-u_{i+1}>0\quad (i=1,\ldots,q-1).
\end{equation}
Suppose each adjacent difference $C_i-C_{i+1}$ changes sign from negative to positive in a bracket inside $[1,1+d]$, with disjoint brackets ordered by $i$. At every $b\in[1,1+d]$ suppose each outside design is either infeasible at $b$ or has fixed-load peak strictly above at least one of these $q$ designs. Then for uncertainty $[1-\delta,1+\delta]$, $0\le\delta\le d$, the minimizing design visits $1,\ldots,q$ in order. Each switch occurs at $\delta=b_i-1$ for exactly one zero $b_i$ of the adjacent difference. Only the adjacent pair ties there.
\end{proposition}
\begin{proof}
Lemma~\ref{lem:slope} makes all $q$ peaks increasing and the adjacent differences strictly increasing. Thus each robust peak among them equals $C_i(1+\delta)$, and each adjacent difference has one zero. Between consecutive zeros, the signs order the peaks downward to the winner and upward thereafter. The same argument gives precisely the specified tie at each zero. An outside design, if feasible, has robust peak at least its value at $1+\delta$, which exceeds a feasible robust competitor. Its own peak need not increase.
\end{proof}

\section{Computing bounds that decide a comparison}\label{sec:bounds}
\subsection{Time, model and scenario error}
Two different errors can hide a peak. The samples may miss a maximum between nodes, and the sampled waveform may itself approximate the desired output. The next bound separates these effects so that we can decide whether to add phase nodes or restore omitted states.

\begin{theorem}[Local peak enclosure]\label{thm:time}
For a prescribed $p,w$, write $g(\tau)=g(\tau,p,w)$. Consider a partition into cells $I=[s,t]$ of length $h_I$, including the wrap-around cell for a circle. Let a surrogate $y$ for $g$ be continuous, with $y|_I\in W^{2,\infty}(I;\R^a)$ and $\norm{y''}\le K_I$ almost everywhere. Let $[l_j,u_j]$ enclose $\norm{y(t_j)}$ at the nodes. If $\norm{g-y}\le e_I$ throughout $I$, then
\begin{equation}\label{eq:time}
 \max\{0,l_s-e_I,l_t-e_I\}\le\max_{\tau\in I}\norm{g(\tau)}
 \le\max\{u_s,u_t\}+K_I h_I^2/8+e_I .
\end{equation}
The maximum of the lower endpoints and that of the upper endpoints enclose the whole peak for this scenario.
\end{theorem}
\begin{proof}
Subtract the linear interpolant $Ly$ of the endpoint vectors. At $\tau$ the error is the negative integral of $y''(v)$ times the nonnegative kernel
\[
 \frac{(\min\{v,\tau\}-s)(t-\max\{v,\tau\})}{t-s}.
\]
Integrating this kernel over $v\in I$ gives $(\tau-s)(t-\tau)/2\le h_I^2/8$. Convexity of the norm bounds $\norm{Ly}$ by the larger endpoint norm. Apply the triangle inequality above and evaluate the true output at the endpoints below. On a circle, extend periodically across the chosen origin. Differentiability of the norm at zero is unnecessary.
\end{proof}

For a fixed curvature bound, halving the phase step quarters the term $K_Ih_I^2/8$ but does nothing to $e_I$. This distinction explains why the two-node ladder cannot be repaired by finer sampling.

For a scalar trigonometric signal $\sum_k(c_k\cos k\theta+s_k\sin k\theta)$ a valid $K$ is $\sum_k k^2\sqrt{c_k^2+s_k^2}$. We use phase derivatives, not time derivatives. The bound need not be sharp to be useful: retain the best node lower bound and bisect only cells whose upper bounds exceed it by more than the requested tolerance. Keep retired upper bounds in the final maximum. With exact values, no model error and bounded curvature, each split requires $K h_I^2/8$ larger than the tolerance. Only finitely many depths can split. With rounding or model error one must also reduce the error floor or return an unresolved interval.

If $w$ is continuous, a finite scenario sample alone gives only a lower bound. For an $\eta$-net and a uniform Lipschitz constant $L_w$ in scenario, add $L_w\eta$ to the largest sampled upper bound, by~\eqref{eq:nonexp}. A polynomial alternative will avoid this allowance in Section~\ref{sec:truss}. An error in the model, a projection error and a solver error can be summed only if each bounds one link of the same chain of outputs in the same norm. A bound already included in a node interval is not charged again.

\paragraph{A finite-horizon alternative.}
For~\eqref{eq:ode}, let an absolutely continuous approximation $\tilde x$ have residual $r=\dot{\tilde x}-F(t,\tilde x,p,w)$. With state Lipschitz constant $L$ on a domain known to contain both trajectories, integrating the difference equation and using Gronwall's inequality gives
\[
 \norm{x(t)-\tilde x(t)}\le e^{Lt}\norm{x(0)-\tilde x(0)}+
 \int_0^t e^{L(t-v)}\norm{r(v)}\,\dd v.
\]
Multiply by an output Lipschitz bound to obtain a contribution to $e_I$. This is a conditional estimate, not a validated integrator. The residual must be bounded between steps, and a periodic start cannot be justified by setting the initial error to zero without further information.

\subsection{From intervals to design statements}\label{sec:decisions}
\paragraph{Pairwise improvement and elimination.}
For full-objective intervals $[L_p,U_p]$ and $[L_q,U_q]$, a feasible $q$ with $U_q<L_p$ improves on $p$ by at least $L_p-U_q$. Overlap leaves the comparison unresolved; it does not establish equality. Given a feasible upper bound $U$, discard an entry only on proven infeasibility or $L_p>U$. This preserves every minimizer, including ties. Bounds from repeated evaluations can be intersected. With a finite feasible catalogue, a unique optimum separated by $\gamma>0$ is isolated once every interval width is below $\gamma/2$: the optimum's upper bound is less than every rival lower bound. Unresolved feasibility must not be treated as rejection.

\paragraph{Global gap.}
Neither a pairwise improvement nor the stationarity condition in Section~\ref{sec:active} bounds the loss to the global optimum. For continuous designs let boxes $B$ cover the feasible set. Given a nonempty finite witness set $Z_B\subset\Zset$, any computable lower bounds on the inner infima in
\begin{equation}\label{eq:box}
 L(B)=\max_{z\in Z_B}\inf_{p\in B\cap\Pset}H(p,z)
 \ \le\ \inf_{p\in B\cap\Pset} C(p)
\end{equation}
can be used in their place on the left. For example, with a branch Lipschitz constant $M_z$ on the box, use a lower endpoint at a center where the branch is defined minus $M_z$ times the covering radius. A box may be rejected with the same strict inequality as a catalogue entry. The feasible incumbent gap is bounded above by $U-\min_B L(B)$ over a complete cover. If the global peak is $M$-Lipschitz and a feasible $h$-net has minimum node lower bound $L_h$, the simpler bound is $U-L_h+Mh$. Both follow by evaluating at a box or a node covering a true minimizer.

\paragraph{Fidelity selection.}
First use a witness to try to exclude the trial. If it survives, compare enlarged peak intervals, reducing time error when the curvature term dominates and increasing model order when the output residual dominates. A feasible upper bound from a previous pass remains usable with the same model and uncertainty set. A stale but valid larger upper bound merely prunes less. A bound from a different load set need not be valid. For the truss, polynomial load dependence lets us exclude rivals at one phase and use slope bounds to locate the switches (Section~\ref{sec:truss}). For the ladders, the residual at the first omitted node bounds the port error (Section~\ref{sec:rom}); active slopes then guide the search over allocations (Section~\ref{sec:continuous}).

\section{How much load uncertainty changes the truss design?}\label{sec:truss}
\subsection{The choice at five percent}
\begin{figure}[htbp]
\centering
\includegraphics[width=.89\linewidth]{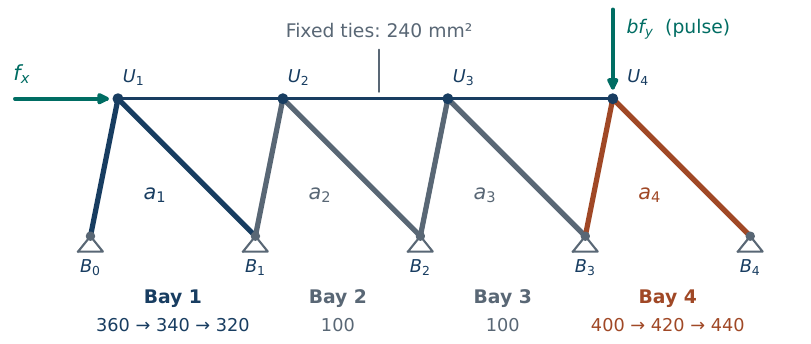}
\caption{Four-bay truss drawn to scale. Each bay is $0.60\,\mathrm{m}$ wide and $0.50\,\mathrm{m}$ high. The pins $B_0,\ldots,B_4$ are fixed. A horizontal force acts at $U_1$ and the uncertain vertical pulse at $U_4$. Numbers below each bay give the area of each leg in $\mathrm{mm}^2$ as the design changes from $A$ to $D$ to $B$. The middle bays and the top ties do not change.}\label{fig:truss}
\end{figure}

At fixed mass, should the first bay give up one area increment to the fourth bay, or two? Figure~\ref{fig:truss} shows the alternatives: leave the nominal design $A$ unchanged, move one increment to obtain $D$, or move two to obtain $B$.

Write $R_a(\delta)$ for the largest absolute input power over a period and all vertical pulse multipliers $b\in[1-\delta,1+\delta]$ for allocation $a$. Table~\ref{tab:truss} encloses this rating at three radii. At five percent, subtract the upper endpoint for $D$ from each rival's lower endpoint. For example, \mbox{$1434.023718-1431.643003=2.380715\,\mathrm{W}$}. Thus
\begin{equation}\label{eq:five}
 R_A(0.05)-R_D(0.05)\ge 2.380715\,\mathrm{W},\qquad
 R_B(0.05)-R_D(0.05)\ge 2.757793\,\mathrm{W}.
\end{equation}
These are comparisons with the two endpoint choices. To establish optimality we must also check feasibility, bound the peak over all admissible loads and exclude the other 3,612 allocations.

\begin{table}[htbp]
\centering
\caption{Four-bay designs and certified ratings. Areas in $\mathrm{mm}^2$ are per leg, in bay order. Upper bounds on absolute axial stress and joint displacement magnitude cover the full period and $0.9\le b\le1.1$. Bold intervals mark the lowest rating at each radius.}\label{tab:truss}
\footnotesize\setlength{\tabcolsep}{2pt}
\begin{tabular*}{\linewidth}{@{\extracolsep{\fill}}lccc@{}}
\toprule
Design & $A$ & $D$ & $B$\\
\midrule
Areas & $(360,100,100,400)$ & $(340,100,100,420)$ & $(320,100,100,440)$\\
\addlinespace[3pt]
\parbox{78pt}{\raggedright Maximum axial stress (MPa)} & 46.812 & 45.214 & 46.846\\
\addlinespace[3pt]
\parbox{78pt}{\raggedright Maximum joint displacement (mm)} & 0.721139 & 0.746115 & 0.773058\\
\midrule
\multicolumn{4}{@{}c@{}}{Robust rating $R_a(\delta)$ in W, by uncertainty radius $\delta$}\\
\midrule
$0\%$ & $\mathbf{[1374.831128,1374.831178]}$ & $[1375.593744,1375.593793]$ & $[1381.226240,1381.226289]$\\
$5\%$ & $[1434.023718,1434.023771]$ & $\mathbf{[1431.642951,1431.643003]}$ & $[1434.400796,1434.400847]$\\
$10\%$ & $[1496.492281,1496.492337]$ & $[1490.815959,1490.816014]$ & $\mathbf{[1490.559382,1490.559436]}$\\
\bottomrule
\end{tabular*}
\end{table}

\paragraph{Same load range, three decisions.}
Suppose the chosen design must remain feasible for every $0.9\le b\le1.1$. To cover the largest possible peak, choose $B$. If the required radius will be specified later, choose $D$ to minimize the worst excess over a designer who knows the radius and need only be feasible at that radius (Section~\ref{sec:regret}). If the mean multiplier is one, choose $A$ to minimize the worst expected peak per period (Section~\ref{sec:mean}).

\subsection{Model and optimal path}
We use the four-bay model of~\cite{companion} with one change: the vertical pulse has an uncertain amplitude. In metres, the fixed pins are $B_i=(0.60i,0)$, $0\le i\le4$, and the free joints are $U_i=(0.60(i-1)+0.10,0.50)$, $1\le i\le4$. The two legs from $U_i$ to $B_{i-1},B_i$ have common area $a_i\in\{100,120,\ldots,460\}$ in $\mathrm{mm}^2$. The area sum is 960. Because each bay has the same pair of lengths, this fixes the material mass. Three ties of area $240\,\mathrm{mm}^2$ join successive free joints.

For bar $e$ of length $L_e$, area $A_e$ in SI units and extension $q_e x$, the stiffness contribution is $EA_e q_e^\top q_e/L_e$. Lump half of $\rho A_e L_e$ at each end and add $1\,\mathrm{kg}$ at each free joint, using $E=70\,\mathrm{GPa}$ and $\rho=2700\,\mathrm{kg/m^3}$. Denote the assembled eight-dimensional stiffness and mass matrices by $K$ and $M$. Let $\theta=\omega t$, $\omega=10\pi\,\mathrm{rad/s}$. Only two load components, in newtons, are nonzero:
\begin{equation}\label{eq:load}
 f_{U_1,x}=10\,000(1+\cos 6\theta),\qquad
 f_{U_4,y}=-24\,000\,b\cos^{128}(\theta/2),\qquad |b-1|\le\delta.
\end{equation}
Write $f=\sum_{k=0}^{64} F_k(b)\cos k\theta$. The forced displacements and the input power are
\begin{align}
 D_k&=K-(k\omega)^2M,\qquad X_k(b)=D_k^{-1} F_k(b),\qquad x=\sum_{k=0}^{64}X_k(b)\cos k\theta,\label{eq:dynamic}\\
 P_a(\theta,b)&=f(\theta,b)^\top\dot x(\theta,b),\qquad C_a(b)=\max_\theta |P_a(\theta,b)|.\label{eq:power}
\end{align}
In this undamped model $M\ddot x+Kx=f$. Multiplying by $\dot x^\top$ shows that $P_a$ is the time derivative of $(\dot x^\top M\dot x+x^\top Kx)/2$. Its integral over a period vanishes for every allocation, even though the peak ratings in Table~\ref{tab:truss} differ.

For $0\le\delta\le0.1$ minimize $R_a(\delta)=\max_{|b-1|\le\delta}C_a(b)$ over the area allocations $a=(a_1,a_2,a_3,a_4)$. Require $D_k\succeq10^6 I$ in N/m for every forcing harmonic, absolute axial stresses at most $160\,\mathrm{MPa}$ and Euclidean joint displacements at most $1\,\mathrm{mm}$ for every admissible $(\theta,b)$. The catalogue before screening has 3,615 entries.

\begin{theorem}[Robust four-bay path, computer-assisted]\label{thm:truss}
For~\eqref{eq:load}--\eqref{eq:power} and the allocations $A,D,B$ in Table~\ref{tab:truss}, there are exactly two switching radii on $[0,0.10]$. They satisfy
\begin{equation}\label{eq:switch}
 0.012357<\delta_1<0.012358,\qquad 0.095831<\delta_2<0.095832.
\end{equation}
The unique minimizer is $A$ for $\delta<\delta_1$, $D$ for $\delta_1<\delta<\delta_2$ and $B$ for $\delta>\delta_2$. At each switch exactly the two adjacent designs minimize. For each of these three designs the worst multiplier is $1+\delta$.
\end{theorem}

\begin{figure}[tbp]
\centering
\includegraphics[width=.94\linewidth]{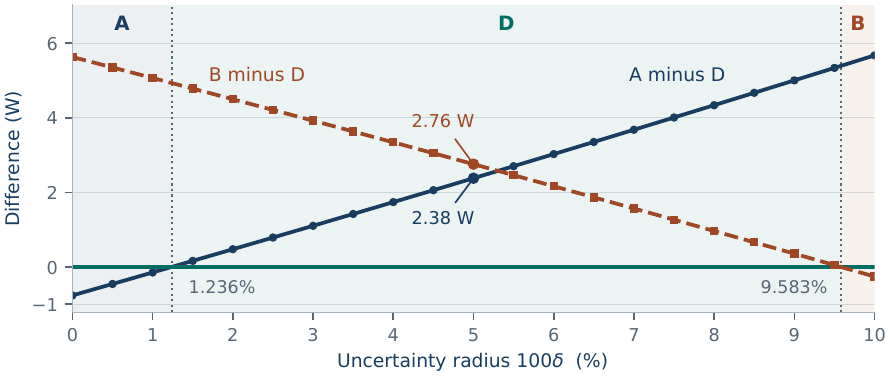}
\caption{Peak power in watts relative to $D$. A positive difference means $D$ needs a lower power rating. At five percent both rivals lie above zero. The two labels there are rounded for display. Markers show fixed-load evaluations at $b=1+\delta$, which give robust peaks for these three designs by Section~\ref{sec:slabs}. Shading identifies the winner. Dotted lines mark bracket midpoints, not fitted crossings.}\label{fig:path}
\end{figure}

\paragraph{Why the design changes.}
In Figure~\ref{fig:path}, each switch moves $20\,\mathrm{mm}^2$ per leg from bay 1, which carries the horizontal load, to bay 4, which carries the uncertain pulse. At nominal load, $D$ costs less than $0.763\,\mathrm{W}$ more than $A$. Its peak grows more slowly with the vertical multiplier, so it recovers that penalty early. Moving a second increment to obtain $B$ lowers the growth rate again, but now the nominal penalty relative to $D$ exceeds $5.63\,\mathrm{W}$. Only near the ten-percent limit does that transfer pay. The slope inequalities below justify this explanation for these three allocations, not for arbitrary changes in area.

\paragraph{What the proof must show.}
The companion work~\cite{companion} reports $[1374.83112,1374.83118]\,\mathrm{W}$ for $A$ at nominal load. We recompute all of Table~\ref{tab:truss} with outward rounding. Step 1 verifies the three designs over the entire load range. Step 2 bounds every other design from below at one phase, for all $1\le b\le1.1$. Step 3 proves that $1+\delta$ is the worst load for each finalist and that adjacent peak differences cross zero only once. This last step turns the fixed-load intervals into robust ratings.

\subsection{Step 1: feasibility and load dependence}\label{sec:bern}
For each catalogue entry, symmetric elimination on $D_{64}-10^6 I$ gives strictly positive pivot lower bounds. This proves the required inequality for all $k\le64$, since $M\succeq0$. For each finalist and each $b\in\{0.9,1.1\}$ we bound axial stress for bar $e$ by $\sum_k |E q_e X_k(b)/L_e|$ and motion at joint $i$ by $\sum_k\norm{X_{k,U_i}(b)}_2$. These sums are convex in $b$, since each response coefficient is affine. The endpoint maxima in Table~\ref{tab:truss} therefore prove robust feasibility.

For each load interval we replace infinitely many inequalities in $b$ by three comparisons. The reason is that force and velocity are each affine in $b$, so their product is quadratic. For $l<h$ set $s=(b-l)/(h-l)$ and $W(\alpha,\beta)=f(\theta,\alpha)^\top\dot x(\theta,\beta)$. Suppress $a$ and the common phase. Bilinearity gives
\begin{align}
 P(\theta,b)&=(1-s)^2 Q_0(\theta)+2s(1-s) Q_1(\theta)+s^2 Q_2(\theta),\label{eq:bern}\\
 Q_0&=W(l,l),\qquad Q_1=\tfrac12\{W(l,h)+W(h,l)\},\qquad Q_2=W(h,h).\notag
\end{align}
These are quadratic Bernstein coefficients, called controls below; see~\cite{garloff} for polynomial range bounds. The middle control is generally \emph{not} the power at the midpoint. The nonnegative weights sum to one, so upper bounds on $\max_\theta |Q_j|$ bound $C(b)$ by their weighted sum. A strict inequality for each control of a difference proves it throughout the load interval. Restriction to a subinterval means re-expanding~\eqref{eq:bern} in its local coordinate.

Each control is a sine polynomial of degree at most 128: multiply the cosine force by the sine velocity and use $2\sin k\theta\cos j\theta=\sin((k+j)\theta)+\sin((k-j)\theta)$. We bound its peak by Theorem~\ref{thm:time}, starting with 64 cells and stopping at an enclosure width of at most $100\,\mu\mathrm{W}$. For example, for design $D$ on $[1,1.1]$ the three control upper bounds in W are
\begin{equation}\label{eq:caps}
 (U_0,U_1,U_2)=(1375.593793,\ 1430.190815,\ 1490.816014).
\end{equation}
On $[0.9,1.1]$ the lower bound at $1.1$ exceeds the other two control upper bounds for each finalist. This already proves the worst endpoint for $\delta=0.1$; intermediate radii require more work.

\subsection{Step 2: excluding the rest of the catalogue at one phase}\label{sec:tail}
The companion work used $\theta_*=2\pi(3/128)$ to test nominal rivals. We use the same phase for a different comparison: a lower bound on each rival must exceed a full-period upper bound for $D$ at \emph{every} multiplier in $[1,1.1]$. In the velocity only, stop after harmonic $H\ge6$. The unscaled vertical cosine coefficients are
\[
 Y_k=-24\,000\,(2-\mathbf 1_{k=0})\,2^{-128}\binom{128}{64-k}.
\]
Above $H$ there is no horizontal forcing. From $\norm{D_k^{-1}}_2\le10^{-6}$ it follows that for $\alpha,\beta\in[1,1.1]$ the error in $W(\alpha,\beta)$ at the witness is at most
\begin{equation}\label{eq:tail}
 T_H=\norm{f(\theta_*,1.1)}_2\,\frac{1.1\omega}{10^6}
 \sum_{k=H+1}^{64} k\,|Y_k\sin(k\theta_*)|.
\end{equation}
Indeed, the force norm increases with $\alpha$ at fixed phase, and the missing velocity is bounded by the sum of the norms of its terms. The same estimate therefore holds on the larger square $[0.9,1.1]^2$. Averaging two mixed products preserves this error bound. The applied force, including its mean, is never truncated.

For each rival $a\notin\{A,D,B\}$ let $q_{a,j,H}$ be the controls of \emph{negative} power at this phase on $[1,1.1]$ using the shortened velocity. Stop as soon as
\begin{equation}\label{eq:kill}
 q_{a,j,H}-T_H-U_j>0\qquad(j=0,1,2).
\end{equation}
The true $C_a(b)$ is at least the negative power there. Equations~\eqref{eq:bern} and~\eqref{eq:caps} now give $C_a(b)>C_D(b)$ for every $b\in[1,1.1]$. The test does not assert that the witness is itself maximizing or that this rival is feasible.

Of 3,612 rivals, 1,911 passed the strict test at $H=16$, 1,698 at 20, two at 24 and one at 28. None passed at the initial $H=12$. The smallest of the recorded control margins was $0.196755\,\mathrm{W}$. This is a uniform lower bound relative to $D$ for the excluded entries, not a gap to the runner-up at a switch. The search used 64,612 positive harmonic indices summed over rivals, versus 231,168 for all 64 at every rival. Each rival also used a second right-hand side at $k=6$ to separate horizontal from vertical response. These counts exclude pivot checks and the finalist computations; they are not timing ratios.

\subsection{Step 3: bounding slopes wherever the peak can occur}\label{sec:slabs}
The witness above is good enough to reject rivals. Treating it as the peak phase when differentiating could nevertheless give the wrong slope. Instead, we first remove phase cells that cannot contain a maximizer and then bound the derivative on every remaining cell.

For each finalist use~\eqref{eq:bern} on $[0.9,1.1]$. Oddness reduces the search to both signs of $P$ on $[0,\pi]$. Put $\theta_j=2\pi j/4096$, $h_\theta=2\pi/4096$. Write $K(Q)=\sum_k k^2|c_k|$ for $Q=\sum_k c_k\sin k\theta$. For a sign $\sigma\in\{-1,1\}$ and a fixed witness $W_*(b)$ with controls $w_d$, discard cell $j$ for this sign if
\begin{equation}\label{eq:cell}
 \max_{i\in\{j,j+1\},\ d\in\{0,1,2\}}
 \{\sigma Q_d(\theta_i)-w_d\}+\frac{h_\theta^2}{8}\max_d K(Q_d)<0.
\end{equation}
Here $W_*(b)$ is a signed power at a feasible phase. The interpolation proof of Theorem~\ref{thm:time} bounds signed values from above by the greater signed endpoint plus the allowance. Since the witness is independent of the phase being tested, the curvature term acts on $Q_d$ alone. Thus no active pair can be discarded.

On this half-period, taking $W_*=-P(\theta_*,b)$ leaves only negative branches: cells 94--101 for $A$, 95--103 for $D$ and 95--104 for $B$ (zero-based). Next divide the load range into 20 closed subintervals (slabs) of width 0.01. On each, select the remaining endpoint with the largest rounded lower bound for negative power at the slab center, and repeat~\eqref{eq:cell} with controls restricted to that slab. The center merely selects the witness; the inequality must hold over the entire slab. Two or three cells per slab and design remain.

\begin{figure}[tbp]
\centering
\includegraphics[width=.97\linewidth]{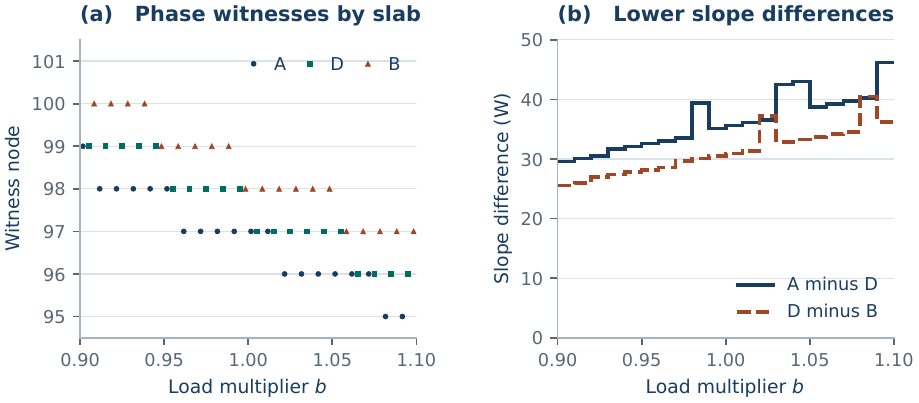}
\caption{Localizing active phases without fixing a maximizer. (a) Index $j$ of the witness $2\pi j/4096$ chosen on each load slab. Symbols are offset horizontally within a slab to show coincident choices. (b) Lower bounds $l_A-u_D$ and $l_D-u_B$ for the slope differences per unit multiplier. Each horizontal segment covers a whole slab.}\label{fig:slopes}
\end{figure}

The derivative $\partial_b P$ is affine in $s$ with endpoint polynomials $10(Q_1-Q_0)$ and $10(Q_2-Q_1)$ on the original interval. Bound $\sigma\partial_bP$ at the four corners of each surviving phase--load rectangle, expanding its range by $h_\theta^2/8$ times the larger curvature bound of these two polynomials. This covers the interior by interpolation in phase and affinity in load. Taking the hull over retained cells gives the active slope intervals in Lemma~\ref{lem:slope}. The minima across all 20 slab tests, in W per unit $b$, are
\begin{equation}\label{eq:minslopes}
 \min l_B=910.613466,\qquad \min(l_A-u_D)=29.614172,\qquad
 \min(l_D-u_B)=25.546006.
\end{equation}
They are minima of computed \emph{lower bounds}, not estimates of the exact smallest derivatives. Figure~\ref{fig:slopes} shows the slab dependence.

\begin{proof}[Completion of the proof of Theorem~\ref{thm:truss}]
The slope inequalities prove~\eqref{eq:chain} on the whole load range and place each finalist's worst load at the right endpoint. For every outsider $c$ feasible at radius $\delta$, Step 2 now gives
\[
 R_c(\delta)\ge C_c(1+\delta)> C_D(1+\delta)=R_D(\delta).
\]
No slope bound for $c$ is needed. Bisection with fixed-load peak widths at most $5\,\mu\mathrm{W}$ gives the following signed differences, in $\mu\mathrm{W}$, at the two ends of each multiplier bracket:
\[
\begin{array}{c@{\quad}c@{\quad}rr}
\toprule
\text{Difference} & [b_{\mathrm{L}},b_{\mathrm{R}}] & b_{\mathrm{L}} & b_{\mathrm{R}}\\
\midrule
 C_A-C_D&[1.012357,1.012358]&[-35,-25]&[27,37]\\
 C_D-C_B&[1.095831,1.095832]&[-58,-48]&[3,13]\\
\bottomrule
\end{array}
\]
Both gaps change sign strictly. For example, the last $3\,\mu\mathrm{W}$ lower bound proves $C_D>C_B$ at $b=1.095832$. The positive difference bound in~\eqref{eq:minslopes} rules out a second crossing. Subtract one from each multiplier to obtain the radius brackets in~\eqref{eq:switch}. Proposition~\ref{prop:path} with $q=3$ and $d=0.1$ gives the stated path.
\end{proof}

\paragraph{Engineering size of the effect.}
At five percent, Step 2 gives a margin of at least $0.196755\,\mathrm{W}$ over every excluded allocation. Together with~\eqref{eq:five} this bounds the gap to the entire catalogue from below; the larger savings in~\eqref{eq:five} apply only to $A$ and $B$. At ten percent, moving from $A$ to $B$ saves at least $5.932845\,\mathrm{W}$, but the last transfer from $D$ to $B$ saves only $0.256523$ to $0.256632\,\mathrm{W}$. A common uniform output discrepancy $\eta$ with $2\eta<0.256523\,\mathrm{W}$ would preserve the ten-percent ranking if $B$ remained feasible and every possible competitor were covered. This is a required tolerance, not a measured model error (Section~\ref{sec:scope}).

\subsection{Choosing before the uncertainty radius is known}\label{sec:regret}
Suppose the designer must fix the areas before the operating team specifies the required radius. For an allocation feasible over the largest load range, define its worst excess over a designer who knows the radius by
\[
 \mathcal R_a=\max_{0\le\delta\le0.1}\left\{R_a(\delta)-\min_{c\,\text{feasible at }\delta}R_c(\delta)\right\}.
\]
This measures the cost of choosing without knowing the radius. Minimizing the largest absolute rating would give $B$ immediately: the load sets are nested, so $\max_\delta R_a(\delta)=R_a(0.1)$. Regret instead subtracts the best attainable rating at each radius before taking the maximum.

\begin{corollary}[Minimum worst regret]\label{cor:regret}
Design $D$ uniquely minimizes $\mathcal R_a$, with $0.762566\le\mathcal R_D\le0.762665\,\mathrm{W}$. Its greatest regret occurs at the nominal load.
\end{corollary}
\begin{proof}
Before the first switch the regret of $D$ is $C_D-C_A$ at $1+\delta$ and decreases strictly. It vanishes until the second switch and then equals $C_D-C_B$, which increases strictly. By Table~\ref{tab:truss}, the last value is at most $0.256632\,\mathrm{W}$, while the first lies in the asserted interval. The regret of $A$ is at least $5.932845\,\mathrm{W}$ at $\delta=0.1$ and that of $B$ is at least $6.395062\,\mathrm{W}$ at zero. At zero every other allocation outside the three exceeds $D$ by at least $0.196755\,\mathrm{W}$ by Step 2, so its worst regret is at least $0.959321\,\mathrm{W}$. This covers all allocations feasible over the largest range.
\end{proof}

\subsection{What if the load mean is specified instead?}\label{sec:mean}
Now keep the allowed range $[0.9,1.1]$ and require feasibility throughout it. Suppose the only additional information about the distribution of $b$ is its mean $1+m$, with $0\le m\le0.1$. In the language of distributionally robust optimization~\cite{kuhn}, consider
\begin{equation}\label{eq:mean}
 J_a(m)=\sup_{\mathbb Q:\,\mathbb Q([0.9,1.1])=1,\ \mathbb E_{\mathbb Q}b=1+m}
 \mathbb E_{\mathbb Q}\big[C_a(b)\big].
\end{equation}
The phase maximum is inside the expectation. This criterion prices the peak in each operating period, rather than sizing for the most adverse possible period. The mean is stipulated, not estimated from observations.

\begin{proposition}[Mean-constrained design path]\label{prop:mean}
The unique minimizers of~\eqref{eq:mean} are successively $A,D,B$, with adjacent ties at two mean shifts $m_1,m_2$ satisfying
\[
 0.007413<m_1<0.007416,\qquad 0.095422<m_2<0.095424.
\]
For all three finalists a worst distribution assigns probability $\lambda=(0.1+m)/0.2$ to $1.1$ and the remainder to $0.9$.
\end{proposition}
\begin{proof}
Let $C^-_a=C_a(0.9)$ and $C^+_a=C_a(1.1)$. For each finalist, $\max_\theta|Q_1|$ is at least $11.470696\,\mathrm{W}$ below $(C^-_a+C^+_a)/2$ on this range. The three control peaks below and the ten-percent row of Table~\ref{tab:truss} give the comparison in W.
\[
\begin{array}{c@{\qquad}c@{\qquad}r}
\toprule
 a & C^-_a & \text{Upper bound for }\max_\theta |Q_1|\\
\midrule
 A &[1266.280458,1266.280502]&1368.739888\\
 D &[1272.865947,1272.865991]&1369.808263\\
 B &[1283.820987,1283.821031]&1375.719488\\
\bottomrule
\end{array}
\]
Substituting in~\eqref{eq:bern} with $s=(b-0.9)/0.2$ gives $C_a(b)\le(1-s)C^-_a+s C^+_a$. Taking expectations replaces $s$ by $\lambda$; the endpoint law attains this upper bound. No convexity of $C_a$ between arbitrary interior points is required.

For an outsider the same endpoint law gives a \emph{lower} bound. Reuse its shortened velocity in Step 2 at $b=0.9$, subtract~\eqref{eq:tail}, and subtract the upper bound on $C^-_D$. Combine that difference with the last control margin from~\eqref{eq:kill} using weights $1-\lambda,\lambda$. The smallest resulting lower bounds on $J_a-J_D$ across outsiders are $1.531448\,\mathrm{W}$ at $m=0$ and $0.835153\,\mathrm{W}$ at $m=0.1$. Each individual lower bound is affine in $m$, so positivity at both ends excludes every outsider throughout. Finally, at the two ends of the first stated bracket, interval substitution into the affine formula gives $J_A-J_D$ respectively below $-49$ and above $34$ in $\mu\mathrm{W}$. At the ends of the second, $J_D-J_B$ is below $-2$ and above $1$ in $\mu\mathrm{W}$. Each difference is affine with one sign change, proving the ordering.
\end{proof}

For example, at $\delta=0.01$ the rating problem chooses $A$ because $0.01<\delta_1$. At $m=0.01$ the expected-peak problem chooses $D$ because $m_1<0.01<m_2$. The first condition narrows the load range to $[0.99,1.01]$; the second keeps $[0.9,1.1]$ and sets the mean to $1.01$. These are different decisions, not two estimates of the same switch.

\section{When does a reduced model select the right design?}\label{sec:rom}
\begin{figure}[htbp]
\centering
\includegraphics[width=.96\linewidth]{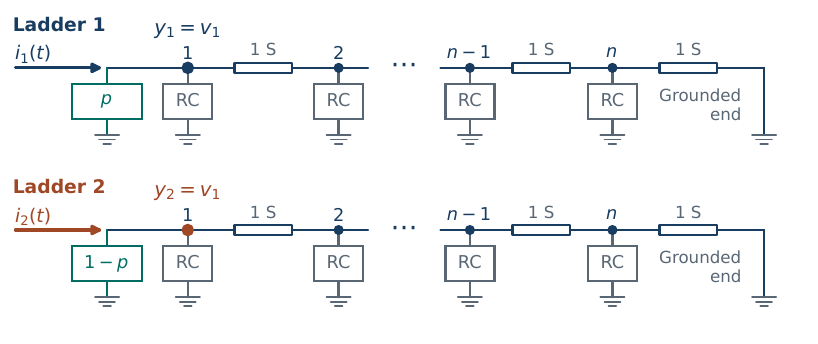}
\caption{Two electrically independent ladders share a design budget. Each current $i_i(t)$ enters at node 1, where the voltage $y_i$ is measured relative to ground. Each RC block has a conductance of $(1/16)\,\mathrm{S}$ in parallel with a capacitance of $(1/8)\,\mathrm{F}$. The additional shunts at node 1 are $p\,\mathrm{S}$ and $(1-p)\,\mathrm{S}$. Node $n$ connects to ground through a further $1\,\mathrm{S}$ conductance.}\label{fig:circuit}
\end{figure}

The truss calculation shortened the harmonic expansion of the velocity but kept the force intact. Here we retain every input harmonic and shorten the state vector instead. The designer splits one siemens of extra conductance between two inputs (Figure~\ref{fig:circuit}). The aim is to minimize the larger absolute voltage peak. On a 1-percentage-point grid the best split is $49{:}51$ with two nodes per ladder but $51{:}49$ with 64. Can we certify the second choice without solving for all 64 nodes?

We distinguish the length $n$ of each target ladder from the number $r$ of nodes retained in a calculation. To certify a choice with $r<n$ we need to bound the change in voltage at node 1, not the voltage at the last retained node. The latter will give us a way to compute the former.

\subsection{An output bound for harmonic equations}
The residual measures how far a trial solution misses the full equations. An adjoint solution weights that mismatch by its effect on the chosen output. Suppose a complex harmonic equation $A x=f$ has scalar output $c^*x$. Here $*$ is conjugate transpose and $A$ is nonsingular. For arbitrary lifted approximations $\tilde x,\tilde z$ of $x$ and the adjoint $A^{-*}c$, write $r=f-A\tilde x$, $s=c-A^*\tilde z$. Then
\begin{equation}\label{eq:resid}
 c^*x-c^*\tilde x=\tilde z^*r+s^*A^{-1}r,\qquad
 |s^*A^{-1}r|\le\frac{\norm{s}_2\norm{r}_2}{\beta},\qquad 0<\beta\le\sigma_{\min}(A).
\end{equation}
The identity follows by substituting $c=A^*\tilde z+s$. In particular, keep the correction $\tilde z^*r$ unless it vanishes or is bounded separately. Setting $\tilde z=0$ gives the primal estimate. These are output residual arguments of the type used in reduced models~\cite{feng}. A small relative state residual alone is not a bound on port error near resonance.

For $y(\theta)=\operatorname{Re}\sum_k I_k h_k e^{\ii k\theta}$, suppose $|h_k-\tilde h_k|\le E_k$ for unit-input transfers. The triangle inequality gives a uniform output error
\begin{equation}\label{eq:rompeak}
 e=\sum_k |I_k| E_k,\qquad
 \max_\theta |y(\theta)|\in[\max\{0,L_r-e\},U_r+e],
\end{equation}
where $[L_r,U_r]$ encloses the reduced peak. For multiple ports first expand each interval by its own $e$, then take maxima of their endpoints. This avoids applying the largest error to a port that does not incur it. The same reasoning for mechanical power multiplies a velocity error by a uniform force bound when the force is exact.

\paragraph{Design derivatives.}
For differentiable data and a real parameter $p_j$, differentiating $Ax=f$ and using the exact adjoint $A^*z=c$ gives
\begin{equation}\label{eq:adjoint}
 \partial_j(c^*x)=(\partial_j c)^*x+z^*(\partial_j f-(\partial_j A)x).
\end{equation}
Thus one adjoint per scalar transfer can serve many parameters~\cite{giles}. To obtain a branch gradient take the appropriate real part, phase weight and sign before applying~\eqref{eq:danskin}. For a large sparse problem, projection onto a shared basis of responses at selected frequencies, or a Krylov basis~\cite{bai,benner}, changes the trial vectors in~\eqref{eq:resid}, not the operator whose residual must be controlled. An error bound on values does not by itself bound errors in~\eqref{eq:adjoint}.

\subsection{Two ladders sharing one conductance budget}\label{sec:ladder}
For the ladders in Figure~\ref{fig:circuit}, let $u$ denote the extra conductance at node 1, with $u_1=p$ and $u_2=1-p$, $0\le p\le1$. Use SI units (S, F, A, V) and angular fundamental $1\,\mathrm{rad/s}$, suppressing units in the equations. Write $v$ for the vector of node voltages of ladder $i$. With $e_j$ a coordinate vector, put
\begin{align}
 L_n&=\sum_{j=1}^{n-1}(e_j-e_{j+1})(e_j-e_{j+1})^\top+e_ne_n^\top,\notag\\
 \tfrac18\dot v+(L_n+\tfrac1{16}I+u e_1 e_1^\top)v&= e_1\operatorname{Re}\sum_k I_{ik}e^{\ii k\theta},\qquad y_i=e_1^\top v.\label{eq:circuit}
\end{align}
The real part on the right is the input current $i_i(t)$, with $\theta=t$ in these units. The only nonzero current phasors are
\[
 (I_{11},I_{13},I_{15})=(1,-2\ii/5,1/4),\qquad
 (I_{21},I_{22},I_{24})=(9/10,3/10,\ii/4).
\]
There is no extra factor of two in this real-part convention. Positive shunt conductance gives a stable homogeneous system and a unique periodic solution. Write $C_i(u)=\max_\theta|y_i(\theta,u)|$ for its port peak. We minimize
\begin{equation}\label{eq:ports}
 C(p)=\max\{C_1(p),C_2(1-p)\}=\max_\theta\norm{(y_1(\theta,p),y_2(\theta,1-p))}_\infty .
\end{equation}
The maximizing phases need not coincide. The operating criterion is the larger voltage rating, not their sum.

\subsection{An error bound independent of the omitted length}
Truncating the ladder after node $r$ replaces the connection to node $r+1$ by a unit conductance to ground. If we extend the computed voltages by zeros, the current balance fails at just one node: the first omitted one. This is why the error bound below does not grow with the number of omitted nodes.

Define $\mu_k=1/16+\ii k/8$, $A_n=L_n+u e_1e_1^\top+\mu_k I$ and $h_n=e_1^\top A_n^{-1}e_1$, suppressing $(k,u)$. Project onto the first $r$ coordinates. The leading block is exactly $A_r$ because the diagonal retains the connection to the next node. With $x_r=A_r^{-1}e_1$ let $h_r=(x_r)_1$ and $t_r=(x_r)_r$.

\begin{proposition}[Boundary residual]\label{prop:ladder}
For $0\le u\le1$ and every finite $n\ge r$,
\begin{equation}\label{eq:boundary}
 |h_n-h_r|\le |t_r|^2/|\mu_k|,\qquad
 |h_n-h_r|\le |t_r|/|\mu_k|.
\end{equation}
The first is the primal--dual bound, the second the primal bound. If $n=r$ the exact error is zero.
\end{proposition}
\begin{proof}
For $n>r$ extend $x_r$ by zeros. The sole residual is $t_r e_{r+1}$. Since $A_n$ is complex symmetric and the port vector is real, the conjugate of this extended solution gives a projected adjoint with residual $\overline{t_r}e_{r+1}$. The projected adjoint vanishes beyond node $r$, so the correction $\tilde z^*r_{\mathrm{prim}}$ in~\eqref{eq:resid} is zero. The real symmetric part before the shift, $L_n+u e_1e_1^\top$, is positive semidefinite. Orthogonal diagonalization gives singular values $|\lambda+\mu_k|\ge|\mu_k|$. Apply~\eqref{eq:resid} with this lower bound, then with the zero adjoint.
\end{proof}

The two quantities in~\eqref{eq:boundary} are inexpensive to compute. Eliminating from the grounded end gives
\begin{equation}\label{eq:rec}
 w_0=0,\quad w_j=(2+\mu_k-w_{j-1})^{-1},\quad
 h_r=(1+u+\mu_k-w_{r-1})^{-1},\quad t_r=h_r\prod_{j=1}^{r-1}w_j .
\end{equation}
Each elimination reduces the preceding diagonal by $w_j$ and contributes the same factor in back substitution. The sequence and its product are independent of $u$ and reused. For a length-uniform decay estimate take $q=(33-\sqrt{65})/32<1$, the smaller root of $q(2+1/16-q)=1$. If $|w_{j-1}|\le q$, the real part of the denominator is at least $2+1/16-q$, so $|w_j|\le q$ by induction. Hence
\begin{equation}\label{eq:decay}
 |h_n-h_r|\le \frac{q^{2(r-1)}}{|\mu_k|(1+1/16-q)^2}.
\end{equation}
This explains why a longer omitted tail need not require a larger projection for a fixed accuracy. In the calculations we use the tighter actual $|t_r|$ in~\eqref{eq:boundary}. The decay argument relies on this passive chain and is not a bound for arbitrary sparse networks.

\subsection{A ranking reversal and the cost of resolving it}\label{sec:compare}
\begin{figure}[tbp]
\centering
\includegraphics[width=.97\linewidth]{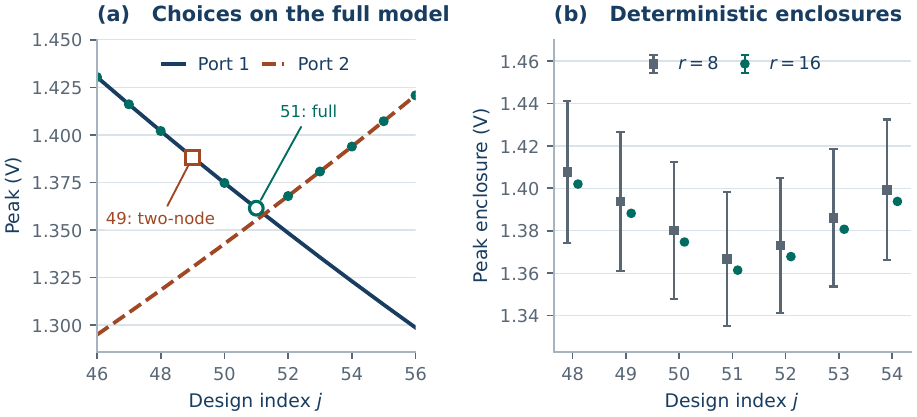}
\caption{(a) Full port peaks for $n=64$, with $j$ the percentage given to ladder 1. Dots mark the larger peak. The square marks the 49\% allocation selected by the two-node-per-ladder model and the open circle marks the 51\% allocation selected by the full 64-node-per-ladder model. Both are evaluated on the full model. (b) Deterministic primal--dual enclosures of the larger full peak, not confidence intervals. Orders are offset horizontally; at $r=16$ the intervals are narrower than the symbols.}\label{fig:ladder}
\end{figure}

On the 1-percentage-point grid $p=j/100$, $j=0,\ldots,100$, the two-node model selects $j=49$ by at least $1.452015\,\mathrm{mV}$. The full model with $n=64$ nodes per ladder selects $j=51$. On that model the two-node choice costs an extra $[26.802179,26.803457]\,\mathrm{mV}$, and even the equal split costs at least $13.274945\,\mathrm{mV}$ (Figure~\ref{fig:ladder}a).

The discrepancy is visible even before optimizing. At $j=50$ the second port sets the rating in the two-node model, exceeding the first by at least $11.561226\,\mathrm{mV}$. In the full model the \emph{first} port sets it, by at least $32.018241\,\mathrm{mV}$. The phase search starts with 16 cells and encloses each model's port peaks to within $1\,\mu\mathrm{V}$. A finer phase search cannot reverse either strict comparison. The missing allowance is for the omitted states.

\paragraph{How to read Table~\ref{tab:rank}.}
The \emph{raw} winner minimizes the peak at order $r$, with phase error enclosed but no allowance for omitted nodes. For the full model, expand each port interval using the primal or primal--dual bound in~\eqref{eq:boundary}, then take the larger peak as in~\eqref{eq:rompeak}. A design \emph{survives} if its lower bound does not exceed the smallest upper bound. A single survivor certifies the winner.

\begin{table}[!hb]
\centering
\caption{Allocation on the 1-percentage-point grid (101 choices). Raw minima are rounded interval midpoints. Survivor counts start afresh at each order and include output error bounds. The primal--dual margin is the lowest rival lower bound minus the smallest upper bound, rounded down to $0.001\,\mathrm{mV}$. The smallest upper bound need not occur at the raw winner. Negative margins are inconclusive. Order 64 is the full reference model.}\label{tab:rank}
\small
\begin{tabular}{@{}rrcrrr@{}}
\toprule
& Raw & Raw minimum &\multicolumn{2}{c}{Survivors}& Dual margin\\
\cmidrule(lr){4-5}
$r$ & $j$ & (V, approximate) & Primal & Primal--dual & (mV)\\
\midrule
1 & 50 & 0.850237 & 101 & 101 & $-4215.399$\\
2 & \textbf{49} & 1.192357 & 101 & 101 & $-2782.004$\\
4 & 50 & 1.360050 & 101 & 101 & $-956.682$\\
8 & 51 & 1.366660 & 101 & 10 & $-56.774$\\
16 & 51 & 1.361416 & 12 & \textbf{1} & $6.018$\\
32 & 51 & 1.361448 & 1 & 1 & $6.395$\\
64 & \textbf{51} & 1.361448 & 1 & 1 & $6.395$\\
\bottomrule
\end{tabular}
\end{table}

At $r=8$ the raw choice is already 51, but the primal--dual bounds still leave ten possibilities. At $r=16$ the primal test leaves twelve, while the primal--dual test leaves only $j=51$.

\begin{corollary}[Length-uniform catalogue decision]\label{cor:cat}
For every finite $n\ge16$ the unique minimizer of~\eqref{eq:ports} over $p=j/100$ is $j=51$, with separation at least $6.018169\,\mathrm{mV}$.
\end{corollary}
\begin{proof}
Using $r=16$ in~\eqref{eq:boundary} and~\eqref{eq:rompeak} gives $[1.361224594,1.361606849]\,\mathrm{V}$ at $j=51$. The smallest other lower bound is at $j=52$. Subtracting the winner's upper bound gives
\[
 1.367625018-1.361606849=0.006018169\,\mathrm{V}.
\]
The bounds hold for every such length, including $n=16$ by conservative enlargement.
\end{proof}

\paragraph{What the hierarchy saves.}
Starting at $r=1$ and doubling the order for survivors only, the primal--dual test stops at 16 after 828 port-peak evaluations and 39,882 phase nodes. The primal test stops at 32 after 1,034 evaluations and 49,890 nodes. Direct enumeration at $n=64$ uses just 202 evaluations and 9,821 nodes. The hierarchy reduces the required model order but uses \emph{more} phase evaluations: the first three orders exclude nothing. These counts do not establish a runtime improvement. The recurrence also makes the full calculation inexpensive here.

As a check at $n=64$, independent dense complex interval solves at $j=49,50,51$ gave overlapping enclosures with~\eqref{eq:rec} for both the first and last entries. The proof uses the recurrence, not agreement between codes.

\section{A continuous allocation and a search over fine grids}\label{sec:continuous}
The length thresholds correspond to different questions. For every finite $n\ge16$ we have a catalogue winner on the 1-percentage-point grid. For $n\ge32$ we prove that each length has a unique continuous optimum. For $n\ge48$ we certify the first two places on five grids. The key to searching fewer designs is monotonicity of the full port peaks. Decreasing harmonic magnitudes alone would not suffice: harmonics can interfere and the maximizing phase can change.

\subsection{What two fixed phases can already prove}
The following estimates use $r=32$ and hold for every finite $n\ge32$. Set $p_0=0.512442$ and fix two witness phases, denoted by $\phi_i$ to distinguish them from the variable phase $\theta$:
\begin{equation}\label{eq:phases}
 \phi_1=2\pi(3806/65536),\qquad \phi_2=2\pi(-155/65536).
\end{equation}
Use the positive reduced voltages at those phases as functions of each port's own shunt $u$. In~\eqref{eq:rec} write $h_r=1/(d_k+u)$, with $\operatorname{Re}d_k>0$. The upper bound $|t_r|^2/|\mu_k|$ is largest at $u=0$ because $|d_k+u|$ increases with $u$. Using that value uniformly gives port error allowances of $31$ and $28\,\mathrm{nV}$. On 64 equal closed subintervals of $[0,1]$, interval evaluation of $-\operatorname{Re}\sum_k I_{ik}e^{\ii k\phi_i}/(d_k+u)^2$ gives upper bounds $-0.625621304$ and $-0.613650255\,\mathrm{V}$ per unit shunt. This proves monotonicity only for the two reduced witnesses.

For $p\le p_0$ use the first witness at $p_0$ minus its error; for $p\ge p_0$ use the second at $1-p_0$ minus its error. The lesser lower bound is $1.358243716\,\mathrm{V}$. The upper bound at $p_0$ is $1.358243980\,\mathrm{V}$, so the global gap there is at most $264\,\mathrm{nV}$. Repeating the two lower tests at the outer edges $p_0\pm10^{-6}$ excludes the exterior: its objective is at least $1.358244978\,\mathrm{V}$. This two-box use of~\eqref{eq:box} localizes the optimum but cannot prove uniqueness. For that we need the sign of every active full-response slope.

\subsection{A bound on every active phase}
\begin{lemma}[Active voltage slope]\label{lem:active}
For a port with harmonics $I_k$, let $h_k$ be the full transfers at shunt $u$ and $|h_k-\tilde h_k|\le E_k$. Suppose $L$ is a lower bound on its full peak. For any real $a>0$, every active signed voltage has derivative with respect to $u$ at most
\begin{equation}\label{eq:acap}
 -aL+\sum_k |I_k|\bigl(|\tilde h_k|+E_k\bigr)\bigl(|\tilde h_k-a|+E_k\bigr).
\end{equation}
\end{lemma}
\begin{proof}
Since $\partial_u A_n=e_1e_1^\top$, differentiating the inverse yields $h_k'=-h_k^2$. For an active sign $\sigma$ and phase $\theta$, add and subtract $a h_k$ inside the differentiated sum:
\[
 \sigma\partial_u y=-a\sigma y+\sigma\operatorname{Re}\sum_k I_k h_k(a-h_k)e^{\ii k\theta}.
\]
At this phase $\sigma y=C_i(u)\ge L$. Use the triangle inequality on each of the other factors. The proof bounds the derivative of the full response without differentiating a transfer error bound.
\end{proof}

\begin{theorem}[Unique allocation, computer-assisted]\label{thm:unique}
For every finite $n\ge32$, the continuous problem~\eqref{eq:ports} has exactly one minimizing allocation $p_n$. Both ports attain the optimal rating, and
\begin{align*}
 0.512442040 &< p_n < 0.512442090,\\
 1.358243814 &\le C(p_n)\le 1.358243835\quad\text{in }\mathrm{V}.
\end{align*}
The bounds are uniform; they do not assert that $p_n$ is identical for all lengths.
\end{theorem}
\begin{proof}
For each port divide $0\le u\le1$ into 32 closed cells. On each use $\tilde h_k=h_{32}(k,u)$ and $E_k$ from the first bound of~\eqref{eq:boundary}. A valid $L$ is a lower endpoint for
\[
 \operatorname{Re}\sum_k I_{ik}\tilde h_k e^{\ii k\phi_i}-\sum_k|I_{ik}|E_k.
\]
Choose the positive scalar $a$ as $3/2$ times the midpoint of the real-part enclosure of the reduced fundamental transfer on that cell. This choice is only for tightness; the inequality holds for any positive $a$. The largest upper bounds in~\eqref{eq:acap} over the 32 cells are $-0.453146606$ and $-0.511772864\,\mathrm{V}$ per unit shunt. Thus $C_1(p)$ decreases strictly, while $C_2(1-p)$ increases strictly by Lemma~\ref{lem:slope}.

\begin{center}
\small
\begin{tabular}{@{}rcc@{}}
\toprule
$p$ & $C_1(p)$ (V) & $C_2(1-p)$ (V)\\
\midrule
0.512442040 & $[1.358243847,1.358243867]$ & $[1.358243787,1.358243804]$\\
0.512442065 & $[1.358243814,1.358243834]$ & $[1.358243818,1.358243835]$\\
0.512442090 & $[1.358243782,1.358243802]$ & $[1.358243850,1.358243867]$\\
\bottomrule
\end{tabular}
\end{center}
The outer trials give opposite strict orders. Continuity and strict monotonicity imply exactly one crossing and strict decrease of the maximum before it and increase after it. Left of the middle trial, its first-port lower bound applies; right of it, its second-port lower bound applies. The smaller of these is therefore a global lower bound. The larger upper endpoint at that trial is a feasible upper bound. This proves the value bracket without inferring equality from overlapping intervals.
\end{proof}

\paragraph{Allocation error from value error.}
The same bounds control the design error, not just its objective. For $p<p_n$ the first port is active, so integration up to the crossing gives $C(p)-C(p_n)\ge0.453146606(p_n-p)$. For $p>p_n$ use the second port and the larger constant $0.511772864$. Consequently, an objective gap at most $\varepsilon\,\mathrm{V}$ implies
\[
 p_n-\frac{\varepsilon}{0.453146606}\le p\le p_n+\frac{\varepsilon}{0.511772864}.
\]
This implication uses strict slope bounds. A small value error need not localize a design when the objective is flat.

\paragraph{The value of knowing the port.}
If a port is announced first and its phase is still chosen last, all the shunt can be assigned to that port. The value becomes $\max_i\min_u C_i(u)=\max_i C_i(1)$. Upper bounds at $u=1$ are $0.920746991$ and $0.912104255\,\mathrm{V}$. The gap to the design-first game is at least $0.437496823\,\mathrm{V}$. Announcing the phase and sign as well can only lower the reversed value, so this is also a lower bound on the gap in~\eqref{eq:order}. In particular, no pure saddle explains this optimum.

\subsection{Certifying winners and runners-up on fine grids}\label{sec:grid}
Consider $p=j/K$ for integers $K\ge1$ and $0\le j\le K$. Once the slope test is available, bracket the crossing by indices at which opposite ports dominate. At a trial midpoint certify the order by comparing one port's lower endpoint to the other's upper endpoint. If the intervals overlap, increase the projection order and tighten the phase allowance. If all prescribed levels fail, return unresolved. With a strict comparison, replace the endpoint with the same dominant port by the trial. When two adjacent indices remain, compare their respective dominant port peaks directly; rounding a continuous minimizer to the nearer grid point need not work for unequal slopes.

\begin{table}[!hb]
\centering
\caption{First and second place for each grid, for every finite $n\ge48$. The gap encloses the runner-up's excess over the winner. Picovolts describe model differences, not instrument precision. Counts are distinct indices, port peaks and phase nodes for the \emph{winner search}, including retries and the last comparison. They exclude the common slope proof and the separate runner-up check described below.}\label{tab:grid}
\small\setlength{\tabcolsep}{4pt}
\begin{tabular*}{\linewidth}{@{\extracolsep{\fill}}rrrrrrr@{}}
\toprule
$K$ & Winner & Runner-up & Gap (pV) & Indices & Peaks & Nodes\\
\midrule
$10^2$ & 51 & 52 & $[6\,018\,171\,959,6\,772\,841\,671]$ & 9 & 30 & 1,435\\
$10^4$ & 5,124 & 5,125 & $[18\,038\,134,18\,070\,142]$ & 16 & 66 & 3,292\\
$10^6$ & 512,442 & 512,443 & $[1\,081\,452,1\,113\,456]$ & 22 & 102 & 5,180\\
$10^8$ & 51,244,206 & 51,244,207 & $[3\,825,3\,836]$ & 29 & 150 & 7,850\\
$10^9$ & 512,442,063 & 512,442,064 & $[180,191]$ & 32 & 172 & 9,105\\
\bottomrule
\end{tabular*}
\end{table}

Each search starts from $[0,K]$. If all required comparisons resolve, halving the bracket up to integer rounding uses at most $2+\lceil\log_2 K\rceil$ distinct indices, including the endpoints. Strict monotonicity excludes all but the last pair from first place. This count does not bound arithmetic work near a tie; retries may be costly or fail. The test levels $(r,\text{phase width in pV})$ are $(8,10^6)$, $(16,10^6)$, $(32,4000)$ and $(48,4)$. Each comparison includes the boundary allowance separately. Because no order exceeds 48, the results of Table~\ref{tab:grid} hold for every $n\ge48$.

For $K=10^9$, only ten of the 172 port-peak evaluations used 48 nodes per ladder. The strict order tests at the last two indices sharpen the continuous location to $0.512442063<p_n<0.512442064$ for $n\ge48$.

\begin{corollary}[First and second place on five grids]\label{cor:runner}
For each $K$ in Table~\ref{tab:grid} and every finite $n\ge48$, the listed winner $j$ and runner-up $j+1$ are unique. Their peak difference lies in the stated interval.
\end{corollary}
\begin{proof}
In each row the crossing lies strictly between $j/K$ and $(j+1)/K$, and the left index wins. Strict decrease before the crossing and strict increase after it leave just two candidates for second place: $j-1$ and $j+1$. Thus the last comparison alone does not prove the runner-up claim.

Let $[L_i,U_i]$ enclose $C(i/K)$ in pV. Interval subtraction gives the right neighbor's excess as $[L_{j+1}-U_j,U_{j+1}-L_j]$. By Theorem~\ref{thm:unique} the left neighbor loses at least $0.453146606/K\,\mathrm{V}$ to the winner. Thus either test suffices to put $j+1$ second:
\[
 L_{j-1}>U_{j+1}\qquad\text{or}\qquad K(U_{j+1}-L_j)<453\,146\,606\,000.
\]
The slope test uses the \emph{upper} gap and succeeds for $K=10^4,10^8,10^9$. For example, at $10^9$ the last two intervals in pV are
\[
 [1358243826780,1358243826786],\qquad [1358243826966,1358243826971].
\]
Their difference is $[180,191]\,\mathrm{pV}$, below the left neighbor's minimum loss of $453.146606\,\mathrm{pV}$.

For the direct test a lower bound on port 1 alone suffices. At $K=100$ the search already evaluated that port at index 50: its lower bound exceeds $U_{52}$ by $6\,497\,856\,678\,\mathrm{pV}$. At $K=10^6$ an order-32 evaluation at 512,441 with phase tolerance $4\,000\,\mathrm{pV}$ gives a lower bound $195\,733\,\mathrm{pV}$ above $U_{512443}$. This costs one extra index, one port peak and 76 phase nodes beyond Table~\ref{tab:grid}. No other row requires a new evaluation.
\end{proof}

\section{Interpretation, limitations and verification}\label{sec:scope}
\subsection{How much unmodelled error would change a decision?}
A narrow interval for a model peak does not measure how well the model represents a specimen. Consider another response law on the same designs and scenarios. Suppose, independently of the numerical bounds, that its output differs from the specified one by at most $\eta_a$ in the output norm, uniformly over all admissible scenario, time, and output choices for design $a$. If the proposed winner $a$ remains feasible, then
\begin{equation}\label{eq:transfer}
 U_a+\eta_a<L_c-\eta_c
\end{equation}
for every possible competing design $c$ suffices to preserve the ranking. This follows twice from~\eqref{eq:nonexp}. One must include any newly feasible competitors. The same argument applies to a supremum of expectations on an unchanged ambiguity set, since each expectation changes by at most the uniform error.

For the truss at ten percent the bound against $D$ is $0.256523\,\mathrm{W}$. Against any outsider it is at least $(0.256523+0.196755)\,\mathrm{W}$, and against $A$ it is larger still. Thus a common error strictly below $0.1282615\,\mathrm{W}$ would suffice if $B$ remained feasible. This is a requirement on the discrepancy, not a bound obtained for a physical structure. For the ladders on the 1-percentage-point grid, Corollary~\ref{cor:cat} gives the analogous sufficient tolerance of strictly less than $3.0090845\,\mathrm{mV}$. On the billion-interval grid, Corollary~\ref{cor:runner} gives a sufficient common tolerance of less than $90\,\mathrm{pV}$. The contrast shows why a finer numerical catalogue does not necessarily provide a more useful physical specification.

There is no positive common tolerance that guarantees the identity of the truss winner arbitrarily close to a switch. Nevertheless the slope bounds localize the ambiguity. Let $G=R_i-R_{i+1}$ have its unique zero at $\delta_*$ and a lower slope bound $s>0$. Lemma~\ref{lem:slope} gives $|G(\delta)|\ge s|\delta-\delta_*|$. A perturbed pair can tie or reverse its strict order only within
\[
 |\delta-\delta_*|\le(\eta_i+\eta_{i+1})/s.
\]
In practice enlarge the certified switch bracket by this amount at both ends, using the corresponding difference bound from~\eqref{eq:minslopes}. This reasoning confines a possible reversal; a uniform bound on values alone does not preserve uniqueness of a perturbed crossing.

\subsection{Which parts scale?}
The truss screen is linear in the catalogue size once the finalist bounds are available. Each rival can be processed independently. It is inexpensive here because a single phase gives a good lower bound for many rivals and the tail estimate is uniform. A load with widely separated peaks at different phases could require multiple witnesses or full peak computations. A resonance can invalidate the inverse bound in~\eqref{eq:tail}. Damping changes the phase symmetry used in Step 3 even when the response remains affine in the load amplitude.

The ladder result separates three costs. A bound uniform in omitted length limits the required state dimension. Monotonicity limits the number of design indices. The phase calculation still has to resolve the actual separations. None of these properties follows from the other two. In particular, the counts in Section~\ref{sec:compare} show that an order hierarchy can require more phase work than direct enumeration. On an unstructured network, certifying a lower singular-value bound, forming full residuals or constructing the basis may dominate the computation. The examples do not benchmark large finite-element models, many independent design coordinates or stochastic inner optimization.

\subsection{A prospective test of the ranking}\label{sec:test}
A first laboratory test could examine whether the two-node-per-ladder prediction differs from the response of a 64-node-per-ladder implementation, as it does in the mathematical model. The relevant comparison is $j=49$ against $j=51$, not two settings separated by a billionth of the budget. An experiment would need to match the component values and forcing in~\eqref{eq:circuit} or document the impedance and time scaling. Measure the component values, source phasors and acquisition loading separately. Fix any model updates on calibration runs before comparing the two settings. Alternate their order across repeated trials, specify a settling criterion based on successive cycles, and record both port voltages and input currents synchronously. Keep the larger absolute port peak in each trial; averaging waveforms before taking the peak would test a different quantity.

If $M$ is the largest absolute sample, each sample error is bounded by $e$ and the actual voltage curvature in phase is bounded by $K$, Theorem~\ref{thm:time} gives the peak interval $[\max\{0,M-e\},M+e+Kh^2/8]$, where $h$ is the largest phase gap. A bound computed from only the commanded harmonics need not cover unmeasured distortion. Uncertain sample times require an additional allowance, for example a slope bound times a timing error in the same coordinate. A reliable comparison needs the upper bound at 51 below the lower bound at 49. Overlap is inconclusive. Even a successful two-setting test would not verify global optimality over the whole catalogue. Repeated-trial variability should be reported separately from deterministic instrument bounds; confidence statements require a sampling model and a coverage level.

A structural test would instead require a validated forced response, with measured damping, boundary compliance and modal properties~\cite{ewins}. At a fixed phase let $\hat f,\hat v$ estimate the applied force and collocated velocity, with Euclidean errors at most $e_f,e_v$. Then
\[
 |f^\top v-\hat f^\top\hat v|\le e_f\norm{\hat v}_2+e_v\norm{\hat f}_2+e_f e_v.
\]
This follows by expanding the product; synchronization error must also be covered. Testing at $b=1.05$ would compare fixed loads. It would not prove the worst-load location for an altered structure. No specimens, measured waveforms or calibration data are used in this article.

\subsection{Reproducing the computations}\label{sec:replication}
The supplied scripts use 128-bit working precision in Arb real and complex ball arithmetic~\cite{arb} through \texttt{python-flint} 0.8.0. Rational input constants are formed from integers. Matrix solves, trigonometric values and polynomial operations propagate enclosures; comparisons use outward-rounded integer endpoints. The proof is computer-assisted, conditional on the equations, the algorithms described here and the arithmetic implementation. It is not a formally checked proof of the software.

\begin{center}
\setlength{\fboxsep}{7pt}
\fcolorbox{ink}{ink!3}{\parbox{\dimexpr\linewidth-2\fboxsep-2\fboxrule\relax}{\small
\textbf{Reproduce the numerical results.} In the submission archive, the working directory is \texttt{anc/Article2/}; when this directory is copied out on its own, it is simply \texttt{Article2/}. From that directory, follow \texttt{README.md} to install the dependencies and run \texttt{python -B reproduce.py} with assertions enabled. The driver recomputes the interval bounds, audits the results and checks all 11 numerical files against the archive.}}
\end{center}
For a quick audit of the archived integers alone, use \texttt{python replication/audit.py}. To rerun the calculations and regenerate all five figures, use NumPy and Matplotlib as well:
\begin{verbatim}
python reproduce.py --figures --output ../article2-run
\end{verbatim}
The output directory must not already exist. Agreement between runs checks reproducibility; floating-point plots play no role in the proofs.

For the five-percent comparison, \texttt{replication/sweep.py} supplies the fixed-load intervals, \texttt{replication/decisions.py} subtracts their endpoints and \texttt{replication/path.py} verifies the worst load and excludes the rest of the catalogue. No interpolation is used. For the two-node reversal see \texttt{replication/ladder.py}. The active slopes in \texttt{replication/unique.py} justify the grid search in \texttt{replication/grid.py}, which records the extra work for second place separately. These paths are relative to the \texttt{anc/Article2/} working directory in the submission archive.

\section{Conclusions}
At five percent uncertainty, moving one area increment from the first bay to the fourth beats both leaving the nominal design unchanged and moving two increments. This intermediate design $D$ also minimizes worst regret if the radius is specified later. Over the full load range, minimizing the required rating selects $B$, whereas minimizing the worst expected peak with mean multiplier one selects $A$. The difference comes from what is known at commitment and which cost the designer must cover.

For the ladders, the two-node-per-ladder model selects 49\%, whereas the certified winner on the one-percentage-point grid is 51\%. A boundary-residual estimate certifies the 51\% choice using 16 nodes per ladder. This reduces the required order, not the number of phase evaluations. Bounding every active slope also proves uniqueness of the continuous optimum and lets us rank the nearest competitors on five grids. In both applications, a witness can reject a rival; a decision requires bounds that cover all remaining responses and the effects of any omitted states.

\end{document}